\documentclass[11pt]{article}
\usepackage[T1]{fontenc}
\usepackage[utf8]{inputenc}
\usepackage{lmodern,microtype}
\usepackage[a4paper,margin=28mm]{geometry}
\usepackage{amsmath,amssymb,amsthm,mathtools}
\usepackage{xcolor}
\usepackage[
    colorlinks=true,
    linkcolor=blue!50!black,
    citecolor=blue!50!black,
    urlcolor=blue!50!black,
    hyperfootnotes=false
]{hyperref}
\numberwithin{equation}{section}
\newtheorem{theorem}{Theorem}[section]
\newtheorem{proposition}[theorem]{Proposition}
\newtheorem{lemma}[theorem]{Lemma}
\theoremstyle{remark}
\newtheorem{remark}[theorem]{Remark}
\newcommand{\ii}{\mathrm i}
\newcommand{\e}{\mathrm e}
\newcommand{\odd}{\text{odd}}
\newcommand{\sfq}{\text{squarefree}}
\newcommand{\sq}{\square}
\newcommand{\Rea}{\operatorname{Re}}
\newcommand{\Ima}{\operatorname{Im}}

\newcommand{\Mellin}[1]{\widehat{#1}}

\title{The Second Moment of Quadratic Dirichlet $L$-Functions\newline
of Prime Conductor}
\author{Jiacheng Li}
\date{}
\begin{document}
\maketitle
\begingroup
\renewcommand{\thefootnote}{}
\footnotetext{Date: December 15, 2026.}
\endgroup
\begingroup
\renewcommand{\thefootnote}{}
\footnotetext{%
\textit{2020 Mathematics Subject Classification.}
Primary 11M06; Secondary 11N36, 11L40.\par
\textit{Keywords.}
Quadratic Dirichlet $L$-functions, prime conductor,
second moment, Selberg sieve, quadratic large sieve.}
\endgroup
\begin{abstract}
We prove an unconditional asymptotic formula for the second
moment of quadratic Dirichlet $L$-functions of prime conductor,
with a relative error of order $1/\log_4 X$.
The proof combines a Selberg sieve estimate for the mean square
of the truncation error in an approximate functional equation
with a uniform estimate for character sums over primes.
The latter uses Heath-Brown's quadratic large sieve
in the explicit form obtained by Z. Liu.
We also evaluate a mixed moment to obtain the stated error term.
\end{abstract}

\section{Introduction}
\subsection{Background and statement of the result}
Moments of $L$-functions play a central role in analytic number
theory. Moment estimates provide information about the size
and distribution of $L$-values and have important applications
to nonvanishing, bounds for individual $L$-values, and
zero-density estimates (for example, see \cite{CI-cubic}
and \cite{Ingham-density}).
In particular, the study of first and second moments, often
with a mollifier, is a standard approach to proving that
a positive proportion of central $L$-values are nonzero
(such as \cite{Sound-quadratic}). Mean-value estimates for $L$-functions and Dirichlet polynomials are also key ingredients in zero-density arguments; see
Montgomery \cite[Chapter~12]{Montgomery-topics} and Iwaniec and Kowalski \cite[Chapters~9--10]{IK}. Such arguments typically require
control over a range of heights, rather than at the central point
alone.

The expected size of a moment depends on the family being averaged.
The work of Katz and Sarnak \cite{KatzSarnak} relates families of
$L$-functions to classical compact groups. Keating and Snaith
\cite{KeatingSnaith} used random matrix models to predict main
terms of moments.

Let $\mathcal F$ denote a set consisting of elements whose analytic conductors are roughly the size of $X$, and write $\langle\cdot\rangle_{\mathcal F}$ as the normalized average of ${\mathcal F}$. Then for a positive integer $k$, we have the following predictions 
\begin{align*}
 \left\langle |L(1/2,f)|^{2k}\right\rangle_{\mathcal F}
 &\asymp(\log X)^{k^2},
 &&\text{unitary},\\
 \left\langle L(1/2,f)^k\right\rangle_{\mathcal F}
 &\asymp(\log X)^{k(k+1)/2},
 &&\text{symplectic},\\
 \left\langle L(1/2,f)^k\right\rangle_{\mathcal F}
 &\asymp(\log X)^{k(k-1)/2},
 &&\text{orthogonal with root number }+1.
\end{align*}
These formulas state
only the main terms. The recipe of Conrey, Farmer, Keating, Rubinstein, and Snaith \cite{CFKRS} gives more detailed expressions, including lower powers of the logarithm.

The family of quadratic Dirichlet $L$-functions has symplectic
symmetry. For a fundamental discriminant $d$, let
$\chi_d(n)=(d/n)$ be the associated primitive quadratic character,
where the symbol is the Kronecker symbol. For positive fundamental
discriminants, the leading moment prediction is
\[
 \sum_{0<d\le X}^{\flat}L(1/2,\chi_d)^k
 \sim C_k^{\mathrm{Sp}}X(\log X)^{k(k+1)/2},
\]
where $\flat$ restricts the sum to fundamental discriminants and
$C_k^{\mathrm{Sp}}>0$ is an explicit constant. In particular, the
first four moments are expected to have logarithmic exponents
$1$, $3$, $6$, and $10$.

Jutila \cite{Jutila-moments} established asymptotic formulas for
the first and second moments of quadratic Dirichlet $L$-functions.
Soundararajan \cite{Sound-quadratic} improved these results and
evaluated the third moment. Young \cite{Young-first,Young-third} obtained improved errors
for the smoothed first and third moments. For the fourth moment, Shen
\cite{Shen-fourth} proved an asymptotic formula under GRH, and Shen and Stucky \cite{ShenStucky}
later obtained an unconditional asymptotic formula with four leading main terms.

Soundararajan
and Young \cite{SoundYoung} obtained an unconditional lower
bound for the second moment of quadratic twists of modular $L$-functions.
They also proved an asymptotic formula under GRH.
Li \cite{Li-twists} later proved this asymptotic
formula unconditionally.

In this paper, we consider the family of quadratic Dirichlet
characters of prime conductor. Sums over primes make this family hard to estimate.
Jutila \cite{Jutila-moments} studied this prime conductor family
and evaluated its first moment.  Baluyot and Pratt \cite{BP}
proved that more than $9\%$ of the central $L$-values associated
with primes $p\equiv1\pmod8$ are nonzero. They also determined
the unconditional order of the second moment.
Moreover, assuming GRH for $\zeta(s)$ and
for all Dirichlet $L$-functions $L(s,\chi_p)$ with
$p\equiv1\pmod8$, they obtained an asymptotic formula for
the second moment. We establish this second moment asymptotic formula unconditionally, with a quantitative error term. 
Our main result states as follows.

\begin{theorem}\label{thm:main}
Put
$$
 c=\frac{1}{144\zeta(2)(1-2^{-1/2})^2}.
 $$
As $X\to\infty$,
\begin{equation}\label{eq:main}
 \sum_{\substack{p\le X\\p\equiv1\ (8)}}  (\log p)L(1/2,\chi_p)^2
 =
 \frac c4X(\log X)^3
 +
 O\!\left(\frac{X(\log X)^3}{\log_4X}\right).
\end{equation}

\end{theorem}
The weight $\log p$ compensates for the density of primes, so
the scale $X(\log X)^3$ agrees with the logarithmic exponent
predicted for a symplectic second moment. 

The main difficulty in removing the GRH assumption is to
obtain sufficient cancellation in the off-diagonal terms
of the truncated moment. In contrast to Baluyot and Pratt
\cite{BP}, who truncate at length
$X^{1/2}/(\log X)^{50}$, we choose a shorter truncation
length $X^{(1-\delta)/2}$, where
$\delta=K/\log_4 X$ for a sufficiently large constant $K$.
This allows us to control the off-diagonal terms
unconditionally, at the cost of a larger truncation error.
A key ingredient of our proof is a uniform estimate for
this error, which, together with the evaluation of a mixed
moment, yields the desired quantitative remainder.

\begin{remark}
Baluyot and Pratt \cite[p.~372]{BP} reported work
in progress by Julio Andrade, Roger Heath-Brown,
Xiannan Li, Maksym Radziwi{\l}{\l}, and
K.~Soundararajan on an unconditional asymptotic
formula for this second moment, but no details of the proof were given there.
\end{remark}

\subsection{Notation and outline of the argument}

Throughout the proof, put
\[
 L=\log X,\qquad h=\log_4X.
\]
The notations $\log_j$ and $\exp_j$ denote the $j$-fold
iteration of the logarithm and exponential functions, respectively. We write $n\sim N$ to mean  that $N\le n<2N$ and $A\asymp B$ to mean that $A\ll B\ll A$. We use $\tau(n)=\sum_{d \mid n}1$, and all unspecified integer variables are
positive. Constants in $O$- and $\ll$-notation may depend on parameters
explicitly fixed in advance, but not on the varying truncation parameter.

Throughout the proof, $\Phi$ denotes a smooth function supported
on $[1/2,1]$, satisfying $0\le\Phi\le1$, and
\[
 \Phi(x)=1
 \qquad
 \left(\frac12+\frac1L\le x\le1-\frac1L\right),
 \qquad
 \|\Phi^{(j)}\|_\infty\ll_j L^j
 \quad(j\ge0).
\]
As in \cite[Section~2]{BP}, when removing the smoothing we also
allow $\Phi$ to be a smooth majorant of the indicator function
of $[1/2,1]$, supported on $[1/2-1/L,1+1/L]$ and satisfying
the same size and derivative bounds.
All estimates below hold uniformly for both choices. In either case,
\[
 \int_0^\infty\Phi(x)\,dx=\frac12+O(L^{-1}).
\]

By a standard smoothing argument and dyadic summation,
it suffices to evaluate
\[
 S(X)=\sum_{p\equiv1\ (8)}
 (\log p)\Phi(p/X)L(1/2,\chi_p)^2.
\]

For $z>0$ define
\begin{equation}\label{eq:omega}
 \omega(z)=\frac{1}{2\pi\ii}\int_{(a)}
 \frac{\Gamma(s/2+1/4)}{\Gamma(1/4)}
 (1-2^{s-1/2})z^{-s}\,\frac{ds}{s},\qquad a>0,
\end{equation}
and put
\begin{equation}\label{eq:A}
 A_\alpha(p)=(2(1-2^{-1/2})^{-2})\sum_{n\ \odd}\frac{\chi_p(n)}{\sqrt n}
 \omega\!\left(\frac{\sqrt\pi n}{p^{\alpha/2}}\right).
\end{equation}
Approximate functional equation \eqref{eq:AFE} gives
\begin{equation}\label{eq:AFE1}
 A_1(p)=L(1/2,\chi_p),\qquad p\equiv1\pmod8.
\end{equation}

For $(\alpha,\beta)=(1-\delta,1-\delta)$ or $(1-\delta,1)$, $0<\delta<1/2$, define
\begin{equation}\label{eq:moments}
 M_{\alpha,\beta}(X)=\sum_{p\equiv1\ (8)}
 (\log p)\Phi\left(\frac pX\right)A_\alpha(p)A_\beta(p).
\end{equation}
Write
\[
 \quad
 T_\delta=M_{1-\delta,1-\delta},\quad
 M_\delta=M_{1-\delta,1},
\]
\[
 R_\delta=\sum_{p\equiv1\ (8)}(\log p)\Phi\left(\frac pX\right)|A_1(p)-A_{1-\delta}(p)|^2.
\]
Expanding the square and using \eqref{eq:AFE1} gives the exact identity
\begin{equation}\label{eq:mixed-identity}
 S(X)=2M_\delta-T_\delta+R_\delta.
\end{equation}

We separately estimate the mixed moment $M_\delta$, the truncated moment $T_\delta$, and the truncation error $R_\delta$.

The mixed moment $M_\delta$ and the truncated second moment $T_\delta$ are treated by the same method. Expanding the two Dirichlet series, we separate the diagonal terms from the off-diagonal terms. For the diagonal terms, where $mn$ is a square, write $m=ra^2$ and $n=rb^2$, with $r$ squarefree.
The main term then follows from the behavior of $\omega$ near
zero, and the prime number theorem in the progression
$p\equiv1\pmod8$.

The off-diagonal terms require a uniform estimate for quadratic
character sums over primes. The decay of $\omega$ allows us
to restrict the product $mn$ to
\[
 mn\le X^{(\alpha+\beta)/2}L^2
 \le X^{1-\delta/2}L^2.
\]
Mellin inversion separates the weights, and the resulting prime
sums are estimated on average over the character conductors.
We divide these conductors into three ranges.
For small conductors, we apply the Siegel--Walfisz theorem \cite[Corollary~11.19, p.~381]{MV}.
For intermediate conductors, we use the explicit formula
together with Jutila's zero-density estimate
\cite{Jutila}, in the form recorded in \cite[(6.4.5)]{BP}.
For large conductors, Vaughan's identity \cite[Proposition~13.4]{IK} reduces the problem
to Type I and Type II sums. The Type I sums are bounded by
the P\'olya--Vinogradov inequality \cite[Theorem 9.18]{MV}, while the Type II sums
are treated by Cauchy--Schwarz and Liu's explicit version of
Heath-Brown's quadratic large sieve
\cite[\S5.1, (37)]{Liu}.

The explicit dependence on the auxiliary exponent in Liu's
estimate allows us to control the off-diagonal terms when
their product length is as large as
\[
 X\exp\!\left(-\frac{\kappa L}{h}\right),
 \qquad h=\log_4X,
\]
for a sufficiently large fixed constant $\kappa$.
We may therefore take $\delta=4\kappa/h$. For this choice, the diagonal calculation
and the off-diagonal estimate give
\begin{align*}
 T_\delta
 &=\frac{c}{8}XL^3(1-\delta)^3
   +O(XL^2),\\
 M_\delta
 &=\frac{c}{16}XL^3(1-\delta)^2(2+\delta)
   +O(XL^2).
\end{align*}

To estimate the truncation error $R_\delta$,
we use the Selberg sieve to turn the sum over primes into a weighted sum over integers. 

After expanding the square, the diagonal terms are bounded
using the nonnegativity of the sieve weight, whereas the
off-diagonal terms are bounded by P\'olya--Vinogradov and
partial summation.

We combine the block estimates by Minkowski's inequality \cite[Theorem~3.5]{Rudin}
in the same prime counting measure. Together with the bounds
for the difference of the two weight functions, this yields
\[
 R_\delta\ll \delta XL^3  ,
 \qquad  \frac{\kappa}{h}<\delta\le1/2.
\]

Combining the estimates for $M_\delta$ and $T_\delta$,
we obtain
\[
 2M_\delta-T_\delta
 =
 \frac{c}{8}XL^3
 (1-3\delta^2+2\delta^3)
 +O(XL^2).
\]
Using the exact identity $S(X)=2M_\delta-T_\delta+R_\delta$, we obtain
\[
 S(X)
 =
 \frac{c}{8}XL^3
 +O\!\left(\frac{XL^3}{h}\right).
\]

Section~2 collects the preliminary results, and Section~3 constructs
the Selberg weights. Section~4 establishes the tail estimate using
the second-moment estimate with Selberg weights proved in Section~5.
Section~6 proves the estimate for character sums over primes.
Section~7 evaluates the truncated and mixed moments by treating
the off-diagonal and diagonal terms separately.
Finally, Section~8 combines these estimates through the mixed-moment
identity to obtain the asymptotic formula for the second moment.

\section{Preliminary results}

\begin{lemma}[{\cite[Lemma 4.1]{BP}}]
\label{lem:OMG}

Fix $0<\varepsilon<1/2$. Uniformly for $0<z\le1$, we have
\[
 \omega(z)=1-2^{-1/2}
 +O_\varepsilon(z^{1/2-\varepsilon}),
 \qquad
 z\omega'(z)=O_\varepsilon(z^{1/2-\varepsilon}).
\]
For any fixed integer $v \ge 0$ and $z \ge 10$, we have
$$
\omega^{(v)}(z)\ll_v e^{-z^2/8}.
$$

\end{lemma}

\begin{lemma}[Approximate functional equation  {\cite[Lemma 4.2]{BP}}]
\label{lem:AFE}
Let $p\equiv1\pmod8$ be a prime, and let
$\chi_p(n)=\left(\frac{n}{p}\right)$.
With $\omega$ defined by \eqref{eq:omega}, we have
\begin{equation}\label{eq:AFE}
 L\!\left(\frac12,\chi_p\right)
 =
 \frac{2}{(1-2^{-1/2})^2}
 \sum_{\substack{n\ge1\\ n\ \mathrm{odd}}}
 \frac{\chi_p(n)}{\sqrt n}\,
 \omega\!\left(\frac{\sqrt{\pi}\,n}{\sqrt p}\right)
 =A_1(p).
\end{equation}
The series converges absolutely.
\end{lemma}

\section{Selberg weights}

We use the Selberg sieve coefficients of
\cite[Section~4.1, equation~(4.20)]{Iwaniec-sieve},
with the sieving primes restricted to odd primes and
local density $g(p)=1/p$.

For $R\ge1$ and odd $d$, put
\[
 G(R)=\sum_{\substack{r\le R\\r\ \odd}}\frac{\mu(r)^2}{\varphi(r)},
 \qquad
 G_d(R)=\sum_{\substack{r\le R\\r\ \odd\\(r,d)=1}}
 \frac{\mu(r)^2}{\varphi(r)},
\]
and define
\[
 \lambda_d=\frac{\mu(d)d}{\varphi(d)}\frac{G_d(R/d)}{G(R)}
 \quad(d\le R,\ d\ \odd),\qquad \lambda_d=0\quad\text{otherwise}.
\]

Set
\[
 W_R(k)=\left(\sum_{d\mid k}\lambda_d\right)^2.
\]
Then $W_R(p)=1$ for primes $p>R$.

\begin{lemma}\label{lem:sieve}
\begin{equation}\label{eq:sieve-facts}
 \sum_d|\lambda_d|\ll R,\qquad
 \sum_{d,e}\frac{\lambda_d\lambda_e}{[d,e]}=\frac1{G(R)}
 \ll\frac1{\log R+1}.
\end{equation}
Consequently, for every interval $I$ of length $O(X)$,
\begin{equation}\label{eq:sieve-mass}
 \sum_{\substack{k\in I\\k\equiv1\ (8)}}W_R(k)
 \ll\frac X{\log R+1}+R^2.
\end{equation}
\end{lemma}
\begin{proof}
Since $G_d(R/d)\le G(R)$,
\[
 \sum_d|\lambda_d|\le\sum_{d\le R}\frac d{\varphi(d)}
 =\sum_{d\le R}\sum_{a\mid d}\frac{\mu(a)^2}{\varphi(a)}
 \le R\sum_{a\ge1}\frac{\mu(a)^2}{a\varphi(a)}\ll R.
\]
Set $u_r=\sum_{r\mid d}\lambda_d/d$. Möbius inversion gives
\[
 u_r=\frac{\mu(r)}{G(R)\varphi(r)}\quad(r\le R,\ r\ \odd),
\]
with $u_r=0$ otherwise. Using $(d,e)=\sum_{r\mid(d,e)}\varphi(r)$,
we obtain
\[
 \sum_{d,e}\frac{\lambda_d\lambda_e}{[d,e]}
 =\sum_r\varphi(r)u_r^2=G(R)^{-1}
 \ll\left(\sum_{\substack{r\le R\\r\ \odd}}\frac{\mu(r)^2}{r}\right)^{-1}
 \ll\frac{1}{\log R+1}.
\]

Finally, for odd $l$ the number of $k\in I$ with $l\mid k$ and
$k\equiv1\pmod8$ is $|I|/(8l)+O(1)$. Expand $W_R$ and apply
\eqref{eq:sieve-facts} to obtain \eqref{eq:sieve-mass}.
\end{proof}

\section{The mean square of the truncation error}\label{sec:tail}

\begin{proposition}\label{prop:tail}
Fix a constant $\kappa>0$. For $\frac{\kappa}{h}<\delta\le1/2$, we have
\begin{equation}\label{eq:tail}
 \sum_{\substack{p\sim X/2\\p\equiv1\ (8)}}
 (\log p)\left|A_1(p)-A_{1-\delta}(p)\right|^2
 \ll \delta XL^3.
\end{equation}
The implied constant is independent of $\delta$.
\end{proposition}

We start with the approximate functional equation. By Lemma \ref{lem:AFE} and \eqref{eq:A}, the left hand of \eqref{eq:tail}
\begin{equation}\label{eq:tail-AFE}  
 \ll
 L\!
 \sum_{\substack{p\sim X/2\\p\equiv1\ (8)}}
 \left|
 \sum_{\substack{n\ge1\\n\ \odd}}
 \frac{\chi_p(n)}{\sqrt n}
 \left\{
 \omega\!\left(\frac{\sqrt\pi n}{p^{1/2}}\right)
 -
 \omega\!\left(\frac{\sqrt\pi n}{p^{(1-\delta)/2}}\right)
 \right\}
 \right|^2.
\end{equation}
For $x \sim X$, write
\[
 v_x(n)=
 \omega\!\left(\frac{\sqrt\pi n}{x^{1/2}}\right)
 -
 \omega\!\left(\frac{\sqrt\pi n}{x^{(1-\delta)/2}}\right).
\]

We divide the inner series into dyadic blocks. For
$N=2^k$, put
\[
 T_N(p)=
 \sum_{\substack{n\sim N\\n\ \odd}}
 \frac{\chi_p(n)}{\sqrt n}v_p(n).
\]
Then
$$
 \sum_{\substack{n\ge1\\n\ \odd}} \frac{\chi_p(n)}{\sqrt n}v_p(n) =\sum_N T_N(p),
$$
where the sum over $N$ goes through powers of two.

Minkowski's inequality \cite[Theorem~3.5]{Rudin} gives
\[
 \left(
 \sum_{\substack{p\sim X/2\\p\equiv1\ (8)}}
 \left|\sum_N T_N(p)\right|^2
 \right)^{1/2}
 \le
 \sum_N
 \left(
 \sum_{\substack{p\sim X/2\\p\equiv1\ (8)}}
 |T_N(p)|^2
 \right)^{1/2}.
\]
Consequently, \eqref{eq:tail-AFE} yields
\begin{equation}\label{eq:tail-minkowski}
 \sum_{\substack{p\sim X/2\\p\equiv1\ (8)}}
 (\log p)\left|A_1(p)-A_{1-\delta}(p)\right|^2
 \ll
 L
 \left[
 \sum_N
 \left(
 \sum_{\substack{p\sim X/2\\p\equiv1\ (8)}}
 |T_N(p)|^2
 \right)^{1/2}
 \right]^2.
\end{equation}

Extend $T_N$ to integers and choose a sieve level $1\le R<X/2$. Since $W_R(k)\ge0$ and $W_R(p)=1$ for $p\sim X/2$, we have
\begin{equation}\label{eq:majorant}
 \sum_{\substack{p\sim X/2\\p\equiv1\ (8)}}
 |T_N(p)|^2
 \le
 \sum_{\substack{k\sim X/2\\k\equiv1\ (8)}}
 W_R(k)|T_N(k)|^2.
\end{equation}

It therefore remains to estimate the weighted second moment of each
$T_N$:

\begin{lemma}\label{lem:weighted-block}
Set
$U=X^{(1-\delta)/2},
 V=X^{1/2},
 H=\log(V/U)=\frac{\delta L}{2}.$
For every dyadic $N\ge1$ and every $1\le R<X/2$, we have
\begin{equation}\label{eq:weighted-block}
    S_N
\ll
b_N^2\log(2N)
\left(
\frac X{\log R+1}+N^2R^2
\right),
\end{equation}
where
$$
S_N=\sum_{\substack{k\sim X/2\\k\equiv1\ (8)}}
W_R(k)|T_N(k)|^2,
\qquad
b_N=
\begin{cases}
\min\{1,(N/U)^{\frac{1}{4}}\},&N\le V,\\
\exp({-(N/V)^2/8}),&N>V.
\end{cases}
$$
\end{lemma}

We prove Lemma~\ref{lem:weighted-block} in Section~\ref{sec:weighted-block}.
We now use it to complete the proof of Proposition~\ref{prop:tail}.

\begin{proof}[Proof of Proposition~\ref{prop:tail}]

For the blocks with $N\le V$, take $R=\sqrt{\frac VN}$. Now we have $t_N:=\log(V/N)\ge0$, hence 
$$
N^2R^2=NV=Xe^{-t_N}\ll \frac{X}{t_N+1}.
$$
Therefore by \eqref{eq:weighted-block}
$$
\sum_{\substack{k\sim X/2\\k\equiv1\ (8)}}
W_R(k)|T_N(k)|^2
\ll
XL \frac{b_N^2 }{t_N+1}.
$$
 Since
$\log(N/U)=H-t_N$, we have
\[
 b_N=\min\{1,\e^{-\frac{1}{4}(t_N-H)}\}.
\]
The numbers $t_N$ are spaced by $\log2$. Hence
$$
 \sum_{N\le V}\frac{b_N}{\sqrt{t_N+1}}
 =
 \sum_{\substack{N\le V\\t_N\le H}}
 \frac1{\sqrt{t_N+1}}
 +
 \sum_{\substack{N\le V\\t_N>H}}
 \frac{\e^{-\frac{1}{4}(t_N-H)}}{\sqrt{t_N+1}}
 \ll 
 1+\int_0^H\frac{dt}{\sqrt{t+1}}
 \ll \sqrt{H}.
$$

Then
\begin{equation}\label{eq:tail-small-sum}
 \sum_{N\le V}\left(
 \sum_{\substack{k\sim X/2\\k\equiv1\ (8)}}
 W_R(k)|T_N(k)|^2
 \right)^{1/2}
 \ll\sqrt {XLH}.
\end{equation}

For the blocks with $N>V$, take $R=1$. Here $b_N=\exp({-(N/V)^2/8})$. Since $N^2R^2> X$, we have by \eqref{eq:weighted-block}

\begin{equation}\label{eq:tail-large-sum}
 \sum_{N> V}\left(
 \sum_{\substack{k\sim X/2\\k\equiv1\ (8)}}
 W_R(k)|T_N(k)|^2
 \right)^{1/2}
\ll\sum_{N> V}\exp({-(N/V)^2/8})N\sqrt{\log N}
 \ll\sqrt {XL}.
\end{equation}

Finally, combine \eqref{eq:tail-minkowski},
\eqref{eq:tail-small-sum}, and \eqref{eq:tail-large-sum}. Using $H=\delta L/2$, we conclude that
\[
 \sum_{\substack{p\sim X/2\\p\equiv1\ (8)}}
 (\log p)|A_1(p)-A_{1-\delta}(p)|^2
 \ll XL^2H
 \ll \delta XL^3.
\]

\end{proof}

By covering the support with a bounded number of dyadic intervals,
the same bound holds for
\[
 \sum_{p\equiv1\ (8)}(\log p)\Phi\left(\frac pX \right)
 \left|A_1(p)-A_{1-\delta}(p)\right|^2,
\]
for either choice of $\Phi$ described in Section~1.2.

\section{A second-moment estimate with Selberg weights}
\label{sec:weighted-block}

\begin{proof}[Proof of Lemma~\ref{lem:weighted-block}]
    Recall that 
$$
S_N=\sum_{\substack{k\sim X/2\\k\equiv1\ (8)}}
W_R(k)|T_N(k)|^2,
$$
Expanding the square, we obtain
\[
 |T_N(k)|^2
 =
 \sum_{\substack{m,n\sim N\\m,n\ \odd}}
 \frac{v_k(m)\overline{v_k(n)}}{\sqrt{mn}}
 \left(\frac{k}{mn}\right).
\]
Write $S_N$ as
\[
 S_N=S_N^{\sq}+S_N^{\ne},
\]
where
\[
 S_N^{\sq}
 = 
 \sum_{\substack{m,n\sim N\\m,n\ \odd\\mn=\sq}}
 \frac1{\sqrt{mn}}
 \sum_{\substack{k\sim X/2\\k\equiv1\ (8)}}
 W_R(k)v_k(m)\overline{v_k(n)}
 \left(\frac{k}{mn}\right),
\]
$$
S_N^{\ne}
= 
 \sum_{\substack{m,n\sim N\\m,n\ \odd\\mn\ne\sq}}
 \frac1{\sqrt{mn}}
 \sum_{\substack{k\sim X/2\\k\equiv1\ (8)}}
 W_R(k)v_k(m)\overline{v_k(n)}
 \left(\frac{k}{mn}\right).
$$
\medskip
\noindent\textit{The diagonal terms.}
If $mn=\sq$, then
\[
 \left(\frac{k}{mn}\right)=\mathbf1_{(k,mn)=1}.
\]
We retain the nonnegative sieve weight without expanding it.
Taking $\varepsilon=1/4$ in Lemma~\ref{lem:OMG}
and applying the chain rule, we obtain, uniformly for $n\sim N$ and $X/2\le x\le X$,
\begin{equation}\label{eq:tail-block-weight}
 |v_x(n)|\ll b_N,~|x\partial_xv_x(n)|\ll b_N.
\end{equation}
Hence
\[
 |S_N^{\sq}|
 \ll
 b_N^2
 \sum_{\substack{m,n\sim N\\m,n\ \odd\\mn=\sq}}
 \frac1{\sqrt{mn}}
 \sum_{\substack{k\sim X/2\\k\equiv1\ (8)}}W_R(k).
\]
Write uniquely $m=ra^2$, $n=rb^2$, where $r$ is odd and
squarefree and $a,b$ are odd. Then
\begin{align}
 \sum_{\substack{m,n\sim N\\m,n\ \odd\\mn=\sq}}
 \frac1{\sqrt{mn}}
 =
 \sum_{\substack{r<2N\\r\ \odd,\ \sfq}}
 \frac1r
 \left(
 \sum_{\substack{a\ \odd\\ra^2\sim N}}\frac1a
 \right)^2
 \ll
 \sum_{r<2N}\frac1r
 \ll\log(2N).
 \label{eq:square-block}
\end{align}
Indeed, each inner harmonic sum is $O(1)$ because its
endpoints have ratio $\sqrt2$; if its lower endpoint is
less than $1$, it contains at most one positive integer.
Using \eqref{eq:sieve-mass}, we conclude that
\begin{equation}\label{eq:block-diag}
 |S_N^{\sq}|
 \ll
 b_N^2\log(2N)
 \left(\frac X{\log R+1}+R^2\right).
\end{equation}

\medskip
\noindent\textit{The off-diagonal terms.}
We now expand the sieve weight:
\[
 W_R(k)=
 \sum_{\substack{d,e\le R\\d,e\ \odd}}
 \lambda_d\lambda_e\,\mathbf1_{[d,e]\mid k}.
\]
Thus
$$
 S_N^{\ne}
 =  \sum_{\substack{d,e\le R\\d,e\ \odd}} \lambda_d\lambda_e \sum_{\substack{m,n\sim N\\m,n\ \odd\\mn\ne\sq}} \frac1{\sqrt{mn}} \sum_{\substack{k\sim X/2\\k\equiv1\ (8)\\ [d,e]\mid k}} v_k(m)\overline{v_k(n)} \left(\frac{k}{mn}\right).
$$
For fixed $d,e,m,n$, put $l=[d,e]$ and $q=mn$.

We first establish the character sum estimate needed here.
For every odd nonsquare $q$ and every interval $J$,
\begin{equation}\label{eq:PV-imprimitive}
 \left|\sum_{u\in J}\left(\frac uq\right)\right|
 \ll\sqrt q\log(2q).
\end{equation}
To see this, write $q=rs^2$ with $r>1$ odd and squarefree,
and let $s_0$ be the product of the primes dividing $s$
but not $r$. Then
\[
 \left(\frac uq\right)
 =
 \left(\frac ur\right)
 \sum_{\substack{e\mid s_0\\e\mid u}}\mu(e).
\]
Since $(e,r)=1$ for $e\mid s_0$, it follows that
\[
 \sum_{u\in J}\left(\frac uq\right)
 =
 \sum_{e\mid s_0}\mu(e)\left(\frac er\right)
 \sum_{\substack{v\in\mathbb Z\\ev\in J}}
 \left(\frac vr\right).
\]
The character $\left(\frac{\cdot}{r}\right)$ is nonprincipal and primitive.
The P\'olya--Vinogradov inequality \cite[Chapter 23]{Davenport} bounds each inner sum
by $O(\sqrt r\log(2r))$. Moreover,
\[
 \sum_{e\mid s_0}1\le s_0\le s.
\]
This proves \eqref{eq:PV-imprimitive}.

If $(l,q)>1$, then $\left(\frac{k}{q}\right)=0$ whenever $l\mid k$.
Otherwise, since $l$ is odd, we may write
\[
 k=l(8u+a),\qquad a\equiv l^{-1}\pmod8.
\]
Choose an integer $v$ with $8v\equiv a\pmod q$. Then
\[
 \left(\frac{k}{q}\right)
 =
 \left(\frac{8l}{q}\right)
 \left(\frac{u+v}{q}\right).
\]
The condition that $k$ lie in an interval is an interval
condition on $u$. Hence \eqref{eq:PV-imprimitive} gives
\begin{equation}\label{eq:PV-progression}
 \sup_{X/2\le y\le X}
 \left|
 \sum_{\substack{X/2\le k<y\\k\equiv1\ (8)\\l\mid k}}
 \left(\frac{k}{q}\right)
 \right|
 \ll\sqrt q\log(2q),
\end{equation}
uniformly in the odd integer $l$.

By \eqref{eq:tail-block-weight},
\[
 \sup_{X/2\le x\le X}
 |v_x(m)\overline{v_x(n)}|\ll b_N^2
\]
and
\begin{align*}
 \int_{X/2}^{X}
 \left|
 \frac{d}{dx}\{v_x(m)\overline{v_x(n)}\}
 \right|\,dx
 &\le
 \int_{X/2}^{X}
 \left(
 |\partial_xv_x(m)|\,|v_x(n)|
 +
 |v_x(m)|\,|\partial_xv_x(n)|
 \right)\,dx\\
 &\ll b_N^2\int_{X/2}^{X}\frac{dx}{x}
 \ll b_N^2.
\end{align*}
Partial summation and \eqref{eq:PV-progression} therefore give
\[
 \left|
 \sum_{\substack{k\sim X/2\\k\equiv1\ (8)\\l\mid k}}
 v_k(m)\overline{v_k(n)}
 \left(\frac{k}{mn}\right)
 \right|
 \ll b_N^2\sqrt{mn}\log(2mn).
\]
The factor $\sqrt{mn}$ cancels the denominator in
$S_N^{\ne}$. There are $O(N^2)$ pairs $(m,n)$, and
$\log(2mn)\ll\log(2N)$. Thus \eqref{eq:sieve-facts} gives
\begin{align}
 |S_N^{\ne}|
 &\ll
 b_N^2N^2\log(2N)
 \left(\sum_{d\le R}|\lambda_d|\right)^2
 \notag\\
 &\ll
 b_N^2N^2R^2\log(2N).
 \label{eq:block-off}
\end{align}
Combining \eqref{eq:block-diag} and \eqref{eq:block-off},
we have proved, for the block under consideration,
\begin{equation}\label{eq:tail-before-R}
 S_N
 \ll
 b_N^2\log(2N)
 \left(
 \frac X{\log R+1}+N^2R^2
 \right).
\end{equation}

\end{proof}

\section{An estimate for character sums over primes}\label{sec:prime-sums}

Our proof uses methods similar to those of Baluyot and Pratt
\cite[\S6]{BP}. We choose somewhat different ranges for the conductors
and use an explicit form of the quadratic large sieve to track
the dependence on its auxiliary parameter.

\begin{lemma}\label{lem:prime}
Recall that $\Phi$ denotes a smooth function supported
on $[1/2,1]$, satisfying $0\le\Phi\le1$, and
$\|\Phi^{(j)}\|_\infty\ll _j L ^j$. For every fixed $B>0$ there is a fixed $\kappa>0$ such that,
uniformly for
\[
 Y\le X\exp(-\kappa L /h),\qquad
 |\Rea z|\le3/ L ,\qquad |\Ima z|\le3 L ^2,
\]
one has
\begin{equation}\label{eq:uniform-prime}
 \sum_{\substack{q\le Y\\q\ \odd,\ q\ne\sq}}
 \frac{\tau(q)}{\sqrt q}
 \left|
 \sum_{p\equiv1\ (8)}
 (\log p)\Phi\left(\frac pX\right)\left(\frac pX\right)^{z/2}\chi_p(q)
 \right|
 \ll_B X L ^{-B}.
\end{equation}

\end{lemma}

We begin the proof by writing $f(x)=\Phi(x)x^{z/2}$.
Then we have
$ \|f\|_\infty\ll1$ and $\|f^{(j)}\|_\infty\ll_j L ^{2j}.$
Define the Mellin transform by
\[
 \Mellin f(w)=\int_0^\infty f(x)x^{w-1}\,dx.
\]
Partial integration gives
\begin{equation}\label{eq:mellin-bounds}
 |\Mellin f(\sigma+\ii t)|
 \ll_j\min\{1, L^{2j}(1+|t|)^{-j}\},
 \qquad
 \int_{\mathbb R}|\Mellin f(\ii t)|\,dt\ll L^2.
\end{equation}

For each odd nonsquare $q\le Y$, write $q=rs^2$ uniquely,
where $r$ is squarefree. Since $Y<X/2$ for sufficiently
large $X$, every prime in the support of $f(p/X)$ exceeds $q$.
Hence $\chi_p(q)=\chi_p(r)$. Also,
\[
 \tau(rs^2)\le\tau(r)\tau(s^2).
\]
For fixed $r$, the condition $rs^2\le Y$ gives
$s\le\sqrt{Y/r}$. Since $\tau(s^2)$ is at most the number of ordered factorizations $s=abc$, we obtain
\[
 \sum_{s\le\sqrt{Y/r}}\frac{\tau(s^2)}s
 \le
 \sum_{abc\le\sqrt{Y/r}}\frac1{abc}
 \le
 \left(\sum_{a\le\sqrt{Y/r}}\frac1a\right)^3
 \ll L ^3.
\]
It follows that the left-hand side of \eqref{eq:uniform-prime}
is bounded by
\begin{equation}\label{eq:reduce-r}
 \ll L ^3
 \sum_{\substack{1<r\le Y\\r\ \odd,\ \sfq}}
 \frac{\tau(r)}{\sqrt r}|P(r)|,
 \qquad
 P(r)=\sum_{p\equiv1\ (8)}(\log p)f(p/X)
 \left(\frac rp\right).
\end{equation}

For odd primes $p$, orthogonality of the four characters modulo $8$
gives
\[
 \mathbf1_{\{p\equiv1\ (8)\}}
 =\frac14\sum_{\nu\in\{1,-1,2,-2\}}
 \left(\frac{\nu}{p}\right).
\]
Consequently,
\[
 P(r)=\frac14\sum_{\nu\in\{1,-1,2,-2\}}
 \sum_{p\ \mathrm{odd}}(\log p)f(p/X)
 \left(\frac{\nu r}{p}\right).
\]
Since $\nu r$ is squarefree, define the primitive real character
\[
 \chi_{\nu r}(n)=
 \begin{cases}
  \displaystyle\left(\frac{\nu r}{n}\right),
    & \nu r\equiv1\pmod4,\\[6pt]
  \displaystyle\left(\frac{4\nu r}{n}\right),
    & \nu r\equiv2,3\pmod4.
 \end{cases}
\]
Its conductor $d$ is $|\nu r|$ in the first case and $|4\nu r|$
in the second. Thus
\[
 r\le d\le8r,
\]
and the odd part of $d$ is exactly $r$. In particular, $d>1$,
so the character is nonprincipal. For odd primes $p$, the identity
$(4/p)=1$ gives
\[
 \left(\frac{\nu r}{p}\right)=\chi_{\nu r}(p).
\]
We therefore have
\[
 |P(r)|
 \le\frac14\sum_{\nu\in\{1,-1,2,-2\}}
 \left|
 \sum_{p\ \mathrm{odd}}(\log p)f\left(\frac pX\right)\chi_{\nu r}(p)
 \right|.
\]
For fixed $r$, the four choices of $\nu$ give distinct primitive
characters. Characters arising from different values of $r$ are
also distinct, since the odd part of their conductor determines $r$.

We divide the primitive characters into three ranges
according to their conductors:
\[
 d\ll L^{b_0},\qquad
 L^{b_0}\ll d\ll X^{1/10},\qquad
 X^{1/10}\ll d\ll Y,
\]
where $b_0>0$ is a sufficiently large fixed constant. We treat these ranges in the next three subsections.

\subsection{Small conductors: the Siegel--Walfisz theorem}

We first consider conductors $d\ll  L ^{b_0}$.
Recall the following form of the Siegel--Walfisz theorem;
see Montgomery and Vaughan
\cite[Corollary~11.19, p.~381]{MV}.

\begin{theorem}[Siegel--Walfisz]
For every fixed $A>0$, uniformly for
$q\le (\log x)^A$ and $(a,q)=1$, we have
\[
 \psi(x;q,a)
 :=\sum_{\substack{n\le x\\n\equiv a\pmod q}}\Lambda(n)
 =\frac{x}{\varphi(q)}
  +O_A\!\left(x\exp(-C\sqrt{\log x})\right),
\]
where $C>0$ is the absolute constant occurring in
\cite[Theorem~11.16]{MV}.
The implied constant may depend on $A$ and is ineffective.
\end{theorem}

Let $\chi$ be a nonprincipal primitive character of conductor
$d\ll  L^{b_0} $. We first deduce an estimate for
\[
 \psi(x,\chi)=\sum_{n\le x}\Lambda(n)\chi(n)
\]
that is uniform for $x\asymp X$.

For sufficiently large $X$, we have
$d\le(\log x)^{b_0+1}$ throughout this range. We may therefore
apply the theorem with the fixed exponent $A=b_0+1$. Since
$\chi$ vanishes on integers not coprime to $d$,
\[
 \psi(x,\chi)
 =\sum_{\substack{a\bmod d\\(a,d)=1}}
   \chi(a)\psi(x;d,a)
   =\frac{x}{\varphi(d)}\sum_{\substack{a\bmod d\\(a,d)=1}}
   \chi(a)
  +O_A\!\left(x\exp(-C\sqrt{\log x})\sum_{\substack{a\bmod d\\(a,d)=1}}
   |\chi(a)|\right).
\]
The main term vanishes because $\chi$ is nonprincipal. Consequently,
\[
 \psi(x,\chi)
 \ll_{b_0}
 \varphi(d)x\exp(-C\sqrt{\log x}).
\]
Using $\varphi(d)\le d\ll L^{b_0}$, we obtain, for every
fixed $H>0$,
\begin{equation}\label{eq:SW-character}
 \psi(x,\chi)\ll_{H,b_0}XL^{-H},
 \qquad x\asymp X.
\end{equation}
Here and below, the implied constants in applications of
Siegel--Walfisz are ineffective.

We next pass from the von Mangoldt sum to the prime sum. 

Chebyshev's estimate \cite[Corollary~2.6, p.~49]{MV} gives
\[
 \sum_{p\le x}\log p\ll x
 \qquad (x\ge2).
\]
 Consequently,
\begin{equation}
     \sum_{\substack{p^k\le x\\k\ge2}}\log p
 \ll x^{1/2}+x^{1/3}\log x
 \ll x^{1/2}.
\end{equation}

Since $|\chi(n)|\le1$, it follows that
\begin{equation}
    \label{eq:Cheby}
     \vartheta(x,\chi)
 :=\sum_{p\le x}(\log p)\chi(p)
 =\psi(x,\chi)+O(x^{1/2}).
\end{equation}

Hence \eqref{eq:SW-character} gives
\begin{equation}\label{eq:SW-prime}
 \vartheta(x,\chi)\ll_{H,b_0}XL^{-H},
 \qquad x\asymp X,
\end{equation}
for every fixed $H>0$.

Partial summation gives
\[
 \sum_p(\log p)f\left(\frac pX\right)\chi(p)
 =
 -\frac1X\int_0^\infty
 \vartheta(t,\chi)f'\left(\frac tX\right)\,dt.
\]
Applying \eqref{eq:SW-prime} with $H=A_0+2$, we conclude that,
for every fixed $A_0>0$,
\begin{equation}\label{eq:SW}
 \sum_p(\log p)f\left(\frac pX\right)\chi(p)
 \ll_{A_0,b_0}XL^{-A_0},
\end{equation}
uniformly for the above values of $z$ and all nonprincipal
primitive characters of conductor at most $ L^{b_0} $.

Since $r\le d$, the condition $d\ll L^{b_0}$ implies
$r\ll L^{b_0}$. Thus \eqref{eq:reduce-r} and
\eqref{eq:SW} show that the contribution from characters
of conductor $d\ll L^{b_0}$ is
\[
 \ll_{A_0,b_0}
 XL^{3-A_0}
 \sum_{r\ll L^{b_0}}\frac{\tau(r)}{\sqrt r}
 \ll_{A_0,b_0} XL^{3+2b_0-A_0}.
\]
Choosing $A_0>B+2b_0+3$ makes this contribution
$O_B(XL^{-B})$.

\subsection{Intermediate conductors: a fixed zero-density estimate}

Next, we consider conductors $L^{b_0} \ll d\ll X^{1/10}$.
Throughout this subsection, $\varepsilon>0$ denotes a
sufficiently small fixed constant, which may vary from
line to line. We divide this range into dyadic intervals $Q\le d<2Q$.
Since $r\le d\le8r$, we have $r\asymp Q$ on each interval.
Using $\tau(r)\ll_\varepsilon r^\varepsilon$
and \eqref{eq:reduce-r}, we find that the contribution
from this range is
\[
 \ll_\varepsilon L^3
 \sum_{\substack{Q=2^j\\
 L^{b_0} \ll Q\ll X^{1/10}}}Q^{\varepsilon} E(2Q),
\]
where
\[
 E(Q):=Q^{-1/2}
 \sum_{\chi\in\mathcal S(Q)}
 \left|
 \sum_p(\log p)f\left(\frac pX\right)\chi(p)
 \right|,
\]
and $\mathcal S(Q)$ denotes the nonprincipal primitive
real characters with conductor at most $Q$.
We now estimate $E(Q)$ uniformly for
$L^{b_0}\ll Q\ll X^{1/10}$.

By \eqref{eq:Cheby} and
$\|f\|_\infty\ll1$, replacing the prime sum by the
corresponding sum weighted by $\Lambda$ introduces an
error $O(X^{1/2})$ for each character. Since there are
$O(Q)$ characters in the sum defining $E(Q)$, the total
error in $E(Q)$ is $O(X^{1/2}Q^{1/2})$.
Then we have
\[
 E(Q)=Q^{-1/2}\sum_{\chi\in\mathcal  S(Q)}
 \left|\sum_n\Lambda(n)f\left(\frac nX\right)\chi(n)\right|+O(X^{1/2}Q^{1/2}).
\]

Mellin inversion gives

\[
f\left(\frac nX\right)=\frac1{2\pi i}\int_{(2)}
\widehat f(w)X^w n^{-w}\,dw.
\]
Since 
\[
\sum_{n=1}^{\infty}\frac{\Lambda(n)\chi(n)}{n^w}
=-\frac{L'}{L}(w,\chi),
\]
we obtain
\begin{align}
 &\sum_n \Lambda(n)f\left(\frac nX\right)\chi(n) \notag\\
 =& \frac{1}{2\pi i}\int_{(2)}
    \left(-\frac{L'}{L}(w,\chi)\right)
    X^w\widehat f(w)\,dw \notag\\
 =& \frac{1}{2\pi i}\int_{(-1/2)}
    \left(-\frac{L'}{L}(w,\chi)\right)
    X^w\widehat f(w)\,dw
    -\sum_{\rho_\chi}X^{\rho_\chi}\widehat f(\rho_\chi)
    -\mathbf{1}_{\{\chi(-1)=1\}}\widehat f(0) \notag\\
 =& -\sum_{\rho_\chi}X^{\rho_\chi}\widehat f(\rho_\chi)
    +O(1). \label{eq:explicit}
\end{align}
Here we shift the line of integration to $\Rea w=-1/2$ and apply the residue theorem. The sum is over nontrivial zeros with multiplicity. The possible contribution from a trivial zero at $s=0$
is absorbed into the error term. There is no pole at one, since the characters are nonprincipal. The contour shift is first carried out at finite heights
chosen to avoid the zeros. We then let these heights tend
to infinity, using \eqref{eq:mellin-bounds}.
The functional equation bounds the integral on
$\Rea w=-1/2$.
This gives the smoothed explicit formula \eqref{eq:explicit},
following the approach in \cite[\S6.4]{BP}.

Write each nontrivial zero as $\rho_\chi=\beta+i\gamma$,
and count zeros with multiplicity throughout.
If $\chi$ has conductor $d$, then for $T\ge1$, we have (see \cite[Chapter~16]{Davenport})
\begin{equation}\label{eq:zero}
     N(T,\chi):=
 \#\{\rho_\chi:|\gamma|\le T\}\ll T\log\bigl(d(T+2)\bigr).
\end{equation}

We shall also use Jutila's zero-density estimate
\cite[(1.7)]{Jutila}, for  $4/5\le \alpha \le1$ and $Q,T\ge2$,

\begin{equation}\label{eq:density}
 N( \alpha ,Q,T):=
 \sum_{d\le Q}
 \sum_{\chi\;(\mathrm{mod}\;d)}^*
 N(\alpha,T,\chi)
 \ll_\varepsilon
 (QT)^{4(1- \alpha )+\varepsilon},
\end{equation}
where $N(\alpha,T,\chi)$ denotes the number of zeros $\rho=\beta+i\gamma$ of $L(s,\chi)$ in the rectangle $\alpha \le \beta \le 1$, $|\gamma| \le T$ and the asterisk restricts the sum to primitive characters.

The sum here includes all primitive characters, so it also
bounds the contribution from the primitive real characters
under consideration.

Put $T=Q^{1/2}$.
We first discard the zeros with $|\gamma|>T$.
By \eqref{eq:mellin-bounds} with $j=20$, the bound for
$N(T,\chi)$, and summation over dyadic intervals in $\gamma$,
their contribution to $E(Q)$ is
\[
 \ll_\varepsilon
 XL^{40}Q^{-9+\varepsilon}\log(2Q)
 \ll XQ^{-2},
\]
provided that $b_0$ is sufficiently large.
Moreover, $\widehat f(\beta+i\gamma)\ll1$ for
$0\le\beta\le1$.
Thus \eqref{eq:explicit}, together with the error from
replacing primes by prime powers, gives
\[
 E(Q)
 \ll
 Q^{-1/2}
 \sum_{\chi\in\mathcal  S(Q)}
 \sum_{\substack{\rho_\chi\\|\gamma|\le T}}
 X^\beta
 +XQ^{-2}
 +X^{1/2}Q^{1/2}.
\]

We separate the zeros according to whether $\beta<4/5$
or $\beta\ge4/5$.
Since $|\mathcal S(Q)|\ll Q$ and $d\le Q$, \eqref{eq:zero} gives
\[
 \sum_{\chi\in\mathcal  S(Q)}N(T,\chi)
 \ll QT\log(2Q(T+2))
 \ll Q^{3/2}L.
\]
Consequently, the zeros with $\beta<4/5$ contribute at most
\[
 Q^{-1/2}
 \sum_{\chi\in\mathcal  S(Q)}
 \sum_{\substack{\rho_\chi\\
 \beta<4/5,\ |\gamma|\le T}}
 X^\beta
 \ll X^{4/5}Q^{1+\varepsilon}L.
\]

For the zeros with $\beta\ge4/5$, we use the identity
\[
 X^\beta
 =
 X^{4/5}
 +L\int_{4/5}^{\beta}X^ \alpha \,d \alpha .
\]
Summing over these zeros and interchanging the finite sum
with the integral, we obtain
\begin{align*}
 \sum_{\chi\in\mathcal  S(Q)}
 \sum_{\substack{\rho_\chi\\
 \beta\ge4/5,\ |\gamma|\le T}}
 X^\beta
 =
 X^{4/5}
 \sum_{\chi\in\mathcal  S(Q)}
 N(4/5,T,\chi)
 +
 L\int_{4/5}^{1}X^ \alpha 
 \sum_{\chi\in\mathcal  S(Q)}
 N(\alpha,T,\chi)
 \,d \alpha .
\end{align*}

Every character in $\mathcal S(Q)$ is primitive and has
conductor at most $Q$. Hence
\begin{align*}
 \sum_{\chi\in\mathcal  S(Q)}
 \sum_{\substack{\rho_\chi\\
 \beta\ge4/5,\ |\gamma|\le T}}
 X^\beta
 &\ll
 X^{4/5}Q^{3/2}L
 +L\int_{4/5}^{1}X^ \alpha 
 N( \alpha ,Q,T)\,d \alpha \\
 &\ll_\varepsilon
 X^{4/5}Q^{3/2}L
 +LQ^\varepsilon
 \int_{4/5}^{1}
 X^ \alpha  Q^{6(1- \alpha )}\,d \alpha ,
\end{align*}
where the last step uses \eqref{eq:density} and $T=Q^{1/2}$.

Since $Q\ll X^{1/10}$, we have, for sufficiently large $X$,
\[
 \log(X/Q^6)\gg L.
\]
It follows that
\begin{align*}
 \int_{4/5}^{1}
 X^ \alpha  Q^{6(1- \alpha )}\,d \alpha 
 =
 X\int_0^{1/5}
 \exp\bigl(-u\log(X/Q^6)\bigr)\,du
 \le
 \frac{X}{\log(X/Q^6)}
 \ll\frac XL.
\end{align*}
Multiplying by $Q^{-1/2}$ and combining
the factors involving $\varepsilon$, we conclude that
\[
 Q^{-1/2}
 \sum_{\chi\in\mathcal  S(Q)}
 \sum_{\substack{\rho_\chi\\
 \beta\ge4/5,\ |\gamma|\le T}}
 X^\beta
 \ll_\varepsilon
 X^{4/5}Q^{1+\varepsilon}L
 +XQ^{-1/2+\varepsilon}.
\]

Combining the estimates above, we obtain
\begin{equation}\label{eq:medium}
 E(Q)
 \ll_\varepsilon
 X^{4/5}Q^{1+\varepsilon}L
 +XQ^{-1/2+\varepsilon}
 +X^{1/2}Q^{1/2+\varepsilon}
 +XQ^{-2}
 \ll_\varepsilon XLQ^{-1/2+\varepsilon}.
\end{equation}
Summing over the dyadic intervals and restoring the factor
$L^3$, we find that the contribution from the intermediate
range is
\[
 \ll_\varepsilon XL^4
 \sum_{\substack{Q=2^j\\
 L^{b_0} \ll Q\ll X^{1/10}}}
 Q^{-1/2+\varepsilon}
 \ll_\varepsilon
 XL^{4-b_0(1/2-\varepsilon)}.
\]
Taking $b_0$ sufficiently large in terms of $B$ and the
fixed $\varepsilon<1/2$ makes this $O_B(XL^{-B})$.

\subsection{Large conductors: the explicit quadratic large sieve}
Finally, we consider conductors $X^{1/10} \ll d\ll Y$. Throughout this subsection, $C$ denotes a positive constant that may vary from line to line and is independent of
$X$, $Q$, $N$, and $\kappa$. 
As in Section~6.2, we divide the conductors into dyadic
intervals $Q/2\le d<Q$. Since $r\le d\le8r$, we have
$r\asymp Q$ on each interval. Using the bound
\[
 \tau(r)\le \exp\left(\frac{CL}{\log L}\right)
 \qquad (r\le X)
\]
and \eqref{eq:reduce-r}, we find that the contribution
from this range is
\[
 \ll L^3\exp\left(\frac{CL}{\log L}\right)
 \sum_{\substack{Q=2^j\\
 X^{1/10}\ll Q\ll Y}} E(Q),
\]
where $E(Q)$ and $\mathcal S(Q)$ are defined in Section~6.2.

Let $\kappa>0$ be the constant in Lemma~\ref{lem:prime}, to be chosen sufficiently large below. Put
\[
 Z=\exp\left(\frac{\kappa L}{3h}\right).
\]
Since $Y\le X\exp(-\kappa L /h)$, the dyadic parameters satisfy
\[
 X^{1/10}\ll Q\ll Y\le X/Z^3.
\]

We write $*$ for Dirichlet convolution. For an arithmetic
function $g$, put
\[
 g_{\le Z}(n)=g(n)\mathbf{1}_{n\le Z},
 \qquad
 g_{>Z}(n)=g(n)\mathbf{1}_{n>Z}.
\]
Vaughan's identity \cite[Proposition 13.4]{IK}, with both
parameters equal to $Z$, gives
\begin{equation}\label{eq:Vaughan}
 \Lambda
 =\Lambda_{\le Z}+\mu_{\le Z}*\log
 -\mu_{\le Z}*\Lambda_{\le Z}*1
 +\mu_{>Z}*\Lambda_{>Z}*1.
\end{equation}
Since $Z<X/2$ for sufficiently large $X$, the first term
vanishes on the support of $f\left(\frac nX \right)$.

Define
\begin{align*}
 E_1(Q)
 &:=
 Q^{-1/2}\sum_{\chi\in\mathcal S(Q)}
 \left|
 \sum_n(\mu_{\le Z}*\log)(n)f\left(\frac nX \right)\chi(n)
 \right|,\\
 E_2(Q)
 &:=
 Q^{-1/2}\sum_{\chi\in\mathcal S(Q)}
 \left|
 \sum_n(\mu_{\le Z}*\Lambda_{\le Z}*1)(n)
 f\left(\frac nX \right)\chi(n)
 \right|,\\
 E_3(Q)
 &:=
 Q^{-1/2}\sum_{\chi\in\mathcal S(Q)}
 \left|
 \sum_n(\mu_{>Z}*\Lambda_{>Z}*1)(n)
 f\left(\frac nX \right)\chi(n)
 \right|.
\end{align*}
By \eqref{eq:Vaughan} and the prime-power estimate above,
\[
 E(Q)\le E_1(Q)+E_2(Q)+E_3(Q)
       +O(X^{1/2}Q^{1/2} L ^2).
\]
We estimate $E_1(Q)$ and $E_2(Q)$ by the
P\'olya--Vinogradov inequality, and $E_3(Q)$ by
the quadratic large sieve.

For $\chi\in\mathcal S(Q)$, the P\'olya--Vinogradov
inequality \cite[Chapter 23]{Davenport} gives

\begin{equation}\label{eq:PV-large}
 \left|\sum_{m\le t}\chi(m)\right|
 \ll Q^{1/2}\log(2Q).
\end{equation}
We shall also use the bounds
\[
 \|f\|_\infty\ll1,
 \qquad
 \int_0^\infty |f'(u)|\,du\ll L ^2.
\]

Expanding the convolution in $E_1(Q)$, we obtain
\[
 E_1(Q)
 \le Q^{-1/2}\sum_{\chi\in\mathcal S(Q)}
 \sum_{a\le Z}|\mu(a)|
 \left|
 \sum_m(\log m)f\left(\frac {am}X \right)\chi(m)
 \right|.
\]
For $a\le Z$, partial summation gives
\[
 \sum_m(\log m)f\left(\frac {am}X \right)\chi(m)
 =
 -\int_0^\infty
 \left(\sum_{m\le t}\chi(m)\right)
 \frac{d}{dt}\left((\log t)f\left(\frac {at}X \right)\right)\,dt.
\]
The integrand is supported on $X/(2a)\le t\le X/a$,
and
\[
 \int_0^\infty
 \left|
 \frac{d}{dt}\left((\log t)f\left(\frac {at}X \right)\right)
 \right|\,dt
 \ll  L ^3.
\]
Thus \eqref{eq:PV-large} implies, uniformly for $a\le Z$,
\[
 \sum_m(\log m)f\left(\frac {am}X \right)\chi(m)
 \ll Q^{1/2}\log(2Q) L ^3.
\]
Since $\#\mathcal S(Q)\ll Q$, $\log(2Q)\ll L $ and $Q\ll X/Z^3$
we conclude that
\begin{equation}
     E_1(Q)\ll QZ L ^4 \ll XL^4Z^{-2}.\label{eq:e1}
\end{equation}

Similarly, expanding the convolution in $E_2(Q)$ gives
\[
 E_2(Q)
 \le Q^{-1/2}\sum_{\chi\in\mathcal S(Q)}
 \sum_{a,b\le Z}|\mu(a)|\Lambda(b)
 \left|\sum_m f\left(\frac {abm}X \right)\chi(m)\right|.
\]
By partial summation and \eqref{eq:PV-large},
\begin{align*}
 \sum_m f\left(\frac {abm}X \right)\chi(m)
 &=
 -\frac{ab}{X}\int_0^\infty
 \left(\sum_{m\le t}\chi(m)\right)f'\left(\frac {abt}X \right)\,dt\\
 &\ll Q^{1/2}L ^3.
\end{align*}
Since
\[
 \sum_{a,b\le Z}|\mu(a)|\Lambda(b)
 \le Z^2\log(2Z)\ll Z^2 L ,
\]
we obtain
\begin{equation}
    E_2(Q)\ll QZ^2 L ^4\ll XL^4Z^{-1}.\label{eq:e2}
\end{equation}

For the remaining term, put
\[
 a(k)=\mu(k)\mathbf{1}_{k>Z},
 \qquad
 b(l)=\sum_{\substack{d\mid l\\d>Z}}\Lambda(d).
\]
Then
\[
 E_3(Q)
 =
 Q^{-1/2}\sum_{\chi\in\mathcal S(Q)}
 \left|
 \sum_k\sum_l a(k)b(l)\chi(kl)f\left(\frac {kl}X \right)
 \right|.
\]

Divide into dyadic rectangles $k\sim K_1$, $l\sim K_2$
with $ K_1K_2  \asymp X$ and $K_i\gg Z$.
Mellin inversion separates the factor $f\left(\frac {kl}X\right)$:
\[
f\left(\frac {kl}X\right)=\frac1{2\pi}
\int_{\mathbb R}\widehat f(it)X^{it}k^{-it}l^{-it}\,dt.
\]
The inner sum therefore becomes

\[
\begin{aligned}
&\sum_{k\sim K_1}\sum_{l\sim K_2}
a(k)b(l)\chi(kl)f\left(\frac {kl}X\right)\\
=&\frac1{2\pi}
\sum_{k\sim K_1}\sum_{l\sim K_2}
a(k)b(l)\chi(kl)
\int_{\mathbb R}\widehat f(it)X^{it}k^{-it}l^{-it}\,dt\\
=&\frac1{2\pi}\int_{\mathbb R}
\widehat f(it)X^{it}
\left(\sum_{k\sim K_1}a(k)k^{-it}\chi(k)\right)
\left(\sum_{l\sim K_2}b(l)l^{-it}\chi(l)\right)\,dt.
\end{aligned}
\]

Its kernel has
$L^1$-norm $O(L^2)$ by \eqref{eq:mellin-bounds}. The twists
$k^{-\ii t},l^{-\ii t}$ do not change coefficient absolute values.
So we only need to estimate
\[
Q^{-1/2}L^2\sum_{\chi\in\mathcal S(Q)}
\left|\sum_{k\sim K_1}a(k)k^{-it}\chi(k)\right|
\left|\sum_{l\sim K_2}b(l)l^{-it}\chi(l)\right|.
\]

Cauchy's inequality gives
\begin{align*}
&Q^{-1/2}L^2
\sum_{\chi\in\mathcal S(Q)}
\left|\sum_{k\sim K_1}a(k)k^{-it}\chi(k)\right|
\left|\sum_{l\sim K_2}b(l)l^{-it}\chi(l)\right|\\
&\le Q^{-1/2}L^2
\left(
 \sum_{\chi\in\mathcal S(Q)}
 \left|\sum_{k\sim K_1}a(k)k^{-it}\chi(k)\right|^2
\right)^{1/2}
\left(
 \sum_{\chi\in\mathcal S(Q)}
 \left|\sum_{l\sim K_2}b(l)l^{-it}\chi(l)\right|^2
\right)^{1/2}.
\end{align*}
We estimate the two factors by Heath-Brown's quadratic
large sieve \cite{HB-sieve}, in the explicit form obtained by Liu
\cite[\S5.1, (37)]{Liu}:
\begin{equation}\label{eq:Liu}
 \sum_{\chi\in\mathcal S(Q)}
 \left|\sum_{n\le N}a_n\chi(n)\right|^2
 \le
 \exp_4(C/\varepsilon)(QN)^\varepsilon(Q+N)
 \sum_{\substack{n_1,n_2\le N\\n_1n_2=\square}}
 |a_{n_1}a_{n_2}|.
\end{equation}

Taking $\varepsilon=2C/h$, for sufficiently large $X$, we have
\[
\exp_4(C/\varepsilon)
\leq \exp(L/h).
\]

Consequently, uniformly for $Q,N\ll X$,
\[
 \exp_4(C/\varepsilon)(QN)^\varepsilon
 \le \exp\left(\frac{CL}{h}\right).
\]

To bound the coefficient sums in \eqref{eq:Liu}, observe
that $n_1n_2$ is a square if and only if
$n_1=ru^2$ and $n_2=rv^2$ for the same squarefree integer
$r$. Thus
\[
 \sum_{\substack{n_1,n_2\le2K\\n_1n_2=\square}}1
 =
 \sum_{\substack{r\le2K\\r\ \mathrm{squarefree}}}
 \left\lfloor\sqrt{\frac{2K}{r}}\right\rfloor^2
 \le 2K\sum_{r\le2K}\frac1r
 \ll K\log(2K).
\]
Since $|a(k)|\le1$ and $|b(l)|\le\log l\ll L$, it follows
that
\begin{align*}
 \sum_{\substack{k_1,k_2\sim K_1\\k_1k_2=\square}}
 |a(k_1)a(k_2)|
 &\ll K_1L,\\
 \sum_{\substack{l_1,l_2\sim K_2\\l_1l_2=\square}}
 |b(l_1)b(l_2)|
 &\ll K_2L^3.
\end{align*}

Apply \eqref{eq:Liu} first with $N=2K_1$ and coefficients
$a(n)n^{-it}\mathbf1_{K_1\le n<2K_1}$, and then with
$N=2K_2$ and coefficients
$b(n)n^{-it}\mathbf1_{K_2\le n<2K_2}$.
Since $|n^{-it}|=1$, we obtain, uniformly for
$t\in\mathbb R$,
\begin{align*}
 \sum_{\chi\in\mathcal S(Q)}
 \left|\sum_{k\sim K_1}a(k)k^{-it}\chi(k)\right|^2
 &\ll
 \exp\left(\frac{CL}{h}\right)(Q+K_1)K_1L,\\
 \sum_{\chi\in\mathcal S(Q)}
 \left|\sum_{l\sim K_2}b(l)l^{-it}\chi(l)\right|^2
 &\ll
 \exp\left(\frac{CL}{h}\right)(Q+K_2)K_2L^3.
\end{align*}
Substituting these bounds into Cauchy's inequality gives
\begin{align*}
&Q^{-1/2}L^2
\sum_{\chi\in\mathcal S(Q)}
\left|\sum_{k\sim K_1}a(k)k^{-it}\chi(k)\right|
\left|\sum_{l\sim K_2}b(l)l^{-it}\chi(l)\right|\\
&\ll
 \exp\left(\frac{CL}{h}\right)L^4Q^{-1/2}
 \sqrt{(Q+K_1)K_1(Q+K_2)K_2}.
\end{align*}
Because $K_1K_2\asymp X$ and $K_1,K_2\gg Z$, we have
$K_1+K_2\ll X/Z$. Hence
\begin{align*}
 &Q^{-1/2}\sqrt{(Q+K_1)K_1(Q+K_2)K_2}\\
 =&
 \sqrt{K_1K_2
 \left(Q+K_1+K_2+\frac{K_1K_2}{Q}\right)}\\
 \ll&
 \sqrt{XQ+\frac{X^2}{Z}+\frac{X^2}{Q}}\\
 \le&
 \sqrt{XQ}+\frac X{\sqrt Z}+\frac X{\sqrt Q}.
\end{align*}

The preceding bound is uniform in $t$, so the Mellin
integral is controlled by
$\int_{\mathbb R}|\widehat f(it)|\,dt\ll L^2$,
which is already included above.
There are at most $O(L^2)$ relevant dyadic rectangles.
Summing their contributions, we obtain, by $\log L=o(L/h)$

\begin{align}
     E_3(Q)
 &\ll
 \exp\left(\frac{CL}{h}\right)
 \left(\sqrt{XQ}+\frac X{\sqrt Z}+\frac X{\sqrt Q}\right)\notag\\
 &\ll X\exp\left(\frac{CL}{h}\right)
\left(Z^{-3/2}+Z^{-1/2}+X^{-1/20}\right)\notag\\
&\ll X\exp\left(\frac{CL}{h}\right)
Z^{-1/2}.
 \label{eq:e3}
\end{align}

Combining \eqref{eq:e1}, \eqref{eq:e2}, and \eqref{eq:e3},
we obtain
\begin{align*}
 E(Q)
 &\le E_1(Q)+E_2(Q)+E_3(Q)
      +O(X^{1/2}Q^{1/2}L^2)\\
 &\ll XL^4Z^{-2}+XL^4Z^{-1}
      +X\exp\left(\frac{CL}{h}\right)Z^{-1/2}
      +XL^2Z^{-3/2}\\
 &\ll X\exp\left(\frac{CL}{h}\right)Z^{-1/2}\\
 &=X\exp\left(-\left(\frac{\kappa}{6}-C\right)
       \frac Lh\right).
\end{align*}

Returning to the bound at the beginning of this subsection,
and noting that there are $O(L)$ dyadic intervals, we find
that the contribution from the large conductor range is
\begin{align*}
 &\ll
 L^3\exp\left(\frac{CL}{\log L}\right)
 \sum_{\substack{Q=2^j\\X^{1/10}\ll Q\ll Y}}E(Q)\\
 &\ll
 XL^4\exp\left(
 \frac{CL}{\log L}
 -\left(\frac{\kappa}{6}-C\right)\frac Lh
 \right)\\
 &\ll
 X\exp\left(-\left(\frac{\kappa}{6}-C\right)\frac Lh\right).
\end{align*}

The constant $C$ in the final bound is independent of
$\kappa$. We now fix $\kappa>6(C+1)$, where $C$ is the
constant in that bound. The contribution is therefore
\[
 \ll X\exp\left(-\frac Lh\right)
 \ll_B XL^{-B},
\]
as required.

\subsection{D\'enouement}

With the parameters chosen in Sections~6.1--6.3,
the contribution from each of the three conductor
ranges is $O_B(XL^{-B})$. These estimates already
include the weights in \eqref{eq:reduce-r} and the
sums over dyadic conductor intervals. Adding the
three contributions proves \eqref{eq:uniform-prime}
and completes the proof of Lemma~\ref{lem:prime}.
\qed

\section{The truncated and mixed moments}
\begin{proposition}\label{prop:moments}
Fix $B=10$ in Lemma \ref{lem:prime}, and let $\kappa$ be its constant.
Put $\delta=4\kappa/h$. Take $X$ large enough such that $0<\delta<1/2$.
Recall that for $A_\alpha$ as defined in \eqref{eq:A} and $(\alpha,\beta)=(1-\delta,1-\delta)$ or $(1-\delta,1)$,
\begin{equation}
 M_{\alpha,\beta}(X)=\sum_{p\equiv1\ (8)}
 (\log p)\Phi\left(\frac pX\right)A_\alpha(p)A_\beta(p).
\end{equation}
 Then

\begin{equation}\label{eq:moment-eval}
 M_{\alpha,\beta}(X)=\frac c8XL^3
 \frac{\alpha^2(3\beta-\alpha)}2+O(XL^2).
\end{equation}
\end{proposition}

Expanding $A_\alpha$ and $A_\beta$, we obtain an inner sum of the form
\[
\sum_{m,n\ \mathrm{odd}}
\frac{\chi_p(mn)}{\sqrt{mn}}\,
\omega\!\left(\frac{\sqrt\pi m}{p^{\alpha/2}}\right)
\omega\!\left(\frac{\sqrt\pi n}{p^{\beta/2}}\right).
\]

Let $M^{\neq}$ and $M^\square$ denote the contributions to
$M_{\alpha,\beta}(X)$ from $mn\neq\square$ and $mn=\square$,
respectively. We estimate these contributions in the next
two subsections.

\subsection{The off-diagonal terms}

For $p \asymp X$ and $1/2\le\alpha\le1$, lemma~ \ref{lem:OMG} gives
\[
 \sum_{\substack{m>X^{\alpha/2}L\\m\ \odd}}
 \frac1{\sqrt m}
 \left|\omega\!\left(\frac{\sqrt\pi m}{p^{\alpha/2}}\right)\right|
 \ll
 e^{-c_1L^2}
 \sum_{m\ge1}\frac1{\sqrt m}
 \exp\!\left(-c_1\frac{m^2}{p^\alpha}\right)
 \ll X^{\alpha/4}e^{-c_1L^2},
\]
where $c_1>0$. Moreover, the boundedness of $\omega$ near
zero and its exponential decay give
\[
 \sum_{m\ \odd}\frac1{\sqrt m}
 \left|\omega\!\left(\frac{\sqrt\pi m}{p^{\alpha/2}}\right)\right|
 \ll p^{\alpha/4}.
\]
The same estimates hold with $\alpha$ replaced by $\beta$.
Consequently, truncating the two series at
\[
 m\le X^{\alpha/2}L,\qquad n\le X^{\beta/2}L
\]
introduces an error
\[
 \ll X^{(\alpha+\beta)/4}e^{-c_1L^2}
\]
in their product for each prime $p$. Since
$\sum_{p\le 2X}\log p\ll X$ and $0\le\Phi\le1$,
the resulting error in $M_{\alpha,\beta}(X)$ is
\[
 \ll X^{1+(\alpha+\beta)/4}e^{-c_1L^2}
 \ll X^{3/2}e^{-c_1L^2}
 =O_A(X^{-A})
\]
for every fixed $A>0$. All implied constants are uniform
for $1/2\le\alpha\le\beta\le1$.

The product length satisfies
\begin{equation}\label{eq:product-length}
 mn\le X^{(\alpha+\beta)/2}L^2
 \le X^{1-\delta/2}L^2
 \le X\exp(-\kappa L/h).
\end{equation}

Write
\[
 g(s)=\frac{\Gamma(s/2+1/4)}{\Gamma(1/4)}(1-2^{s-1/2}).
\]
Mellin inversion gives
\[
\omega\!\left(\frac{\sqrt\pi m}{p^{\alpha/2}}\right)
=
\frac1{2\pi i}\int_{(\frac1L)}
\frac{g(s_1)}{s_1}
\left(\frac{p^\alpha}{\pi}\right)^{s_1/2}
m^{-s_1}\,ds_1,
\]
\[
\omega\!\left(\frac{\sqrt\pi n}{p^{\beta/2}}\right)
=
\frac1{2\pi i}\int_{(\frac1L)}
\frac{g(s_2)}{s_2}
\left(\frac{p^\beta}{\pi}\right)^{s_2/2}
n^{-s_2}\,ds_2.
\]
Combining the two factors involving $p$, we have $p^{\alpha s_1/2}p^{\beta s_2/2}
=X^{(\alpha s_1+\beta s_2)/2}\left(\frac pX\right)^{(\alpha s_1+\beta s_2)/2}.$ 
Then

\begin{align*}
 M^{\neq}
 &=
 \frac{4}{(1-2^{-1/2})^4}
 \frac1{(2\pi i)^2}
 \int_{(\frac1L)}\int_{(\frac1L)}
 \frac{g(s_1)g(s_2)}{s_1s_2}
 \left(\frac{X^\alpha}{\pi}\right)^{s_1/2}
 \left(\frac{X^\beta}{\pi}\right)^{s_2/2}\\
 &\quad\times
 \sum_{\substack{
 m\le X^{\alpha/2}L,\ n\le X^{\beta/2}L\\
 m,n\ \mathrm{odd},\ mn\ne\square}}
 m^{-1/2-s_1}n^{-1/2-s_2}\\
 &\quad\times
 \sum_{p\equiv1\ (8)}
 (\log p)\Phi\left(\frac pX\right)\left(\frac pX\right)^{(\alpha s_1+\beta s_2)/2}
 \chi_p(mn)\,ds_1\,ds_2
 +O_A(X^{-A}).
\end{align*}

Truncate the integrals at $|\Ima s_1|, |\Ima s_2| \le $ and put $z=\alpha s_1+\beta s_2$.
Since $\Rea s_1=\Rea s_2=1/L$ and
$1/2\le\alpha\le\beta\le1$, we have
\[
 |\Rea z|\le \frac2L,\qquad |\Ima z|\le2L^2.
\]
Thus $z$ lies in the range of Lemma~\ref{lem:prime}.
Grouping the terms by $q=mn$, we obtain
\[
\begin{aligned}
&\left|
 \sum_{\substack{
 m\le X^{\alpha/2}L,\ n\le X^{\beta/2}L\\
 m,n\ \mathrm{odd},\ mn\ne\square}}
 m^{-1/2-s_1}n^{-1/2-s_2}
 \sum_{p\equiv1\ (8)}
 (\log p)\Phi\left(\frac pX\right)
 \left(\frac pX\right)^{z/2}\chi_p(mn)
 \right|\\
&\quad\le
 \sum_{\substack{
 q\le X^{(\alpha+\beta)/2}L^2\\
 q\ \mathrm{odd},\ q\ne\square}}
 \frac{\tau(q)}{\sqrt q}
 \left|
 \sum_{p\equiv1\ (8)}
 (\log p)\Phi\left(\frac pX\right)
 \left(\frac pX\right)^{z/2}\chi_p(q)
 \right|
 \ll XL^{-10}.
\end{aligned}
\]

Indeed, since $|m^{-s_1}n^{-s_2}|\le1$, the coefficient
of $q$ is bounded in absolute value by $\tau(q)/\sqrt q$.
The last inequality follows from Lemma~\ref{lem:prime}
with $B=10$ and \eqref{eq:product-length}.

Moreover, on these contours,
\[
 \left|
 \left(\frac{X^\alpha}{\pi}\right)^{s_1/2}
 \left(\frac{X^\beta}{\pi}\right)^{s_2/2}
 \right|
 =e^{(\alpha+\beta)/2}\pi^{-1/L}\ll1,
\]
and
\[
 \int_{-L^2}^{L^2}
 \left|\frac{g(1/L+\ii t)}{1/L+\ii t}\right|\,dt
 \ll\log(2L).
\]
Consequently,
\begin{equation}\label{eq:offdiag}
 M^{\neq}
 =O\bigl(XL^{-10}(\log(2L))^2\bigr)
 =O(XL^{-8}).
\end{equation}

\subsection{The diagonal terms}

Since $mn=\square$, we write uniquely $m=ra^2$, $n=rb^2$, where $r$ is odd and
squarefree and $a,b$ are odd.

Put
\[
 J_W(r)=\sum_{a\ \odd}\frac1a\,
 \omega(\sqrt\pi ra^2/W).
\]
Then
\[
 M^\square
 =
 \frac{4}{(1-2^{-1/2})^4}
 \sum_{p\equiv1\ (8)}
 (\log p)\Phi\left(\frac pX\right)
 \sum_{\substack{r\ge1\\r\ \odd,\ r\ \sfq}}
 \frac{J_{p^{\alpha/2}}(r)J_{p^{\beta/2}}(r)}r
 +O_A(X^{-A}),
\]
for every fixed $A>0$.
Lemma \ref{lem:OMG} and partial summation give
\begin{equation}\label{eq:J-main}
 J_W(r)=\frac{1-2^{-1/2}} {4}\log(W/r)+O(1), \quad r \le W.
\end{equation}
\begin{equation}\label{eq:J-tail}
 J_W(r)\ll_A(r/W)^{-A}, \quad r > W.
\end{equation}
Write $U=p^{\alpha/2}$, $V=p^{\beta/2}$. Then the diagonal at $p$ is
$$
\begin{aligned}
 D_p &=\frac4{(1-2^{-1/2})^4}\sum_{\substack{r\ \odd\\r\ \sfq}}
 \frac{J_U(r)J_V(r)}r+O_A(X^{-A})\\
 &=\frac1{4(1-2^{-1/2})^2}\sum_{\substack{r\le U\\r\ \odd,\ \sfq}}
 \frac{\log(U/r)\log(V/r)}r+O(L^2). 
\end{aligned}
$$
For $r\le U$, the error in this substitution is bounded by
$\sum_{r\le U}(1+\log(V/r))/r\ll L^2$.
For $U<r\le V$, equations \eqref{eq:J-main}--\eqref{eq:J-tail}
give $O(1+\log(V/U))$, and the range $r>V$ contributes $O(1)$.
All constants are uniform in $\alpha,\beta$.

We express the squarefree condition using the Möbius function. Partial summation then yields

\begin{align}
D_p&=-\frac1{4(1-2^{-1/2})^2}\int_1^U
\bigl(\log(U/t)\log(V/t)\bigr)'
\sum_{\substack{r\le t\\r\ \mathrm{odd}}}
\frac{\mu(r)^2}{r}\,dt +O(L^2)\notag\\
&=
\frac1{4(1-2^{-1/2})^2}\int_1^U
\frac{\log(U/t)+\log(V/t)}{t}
\sum_{\substack{r\le t\\r\ \mathrm{odd}}}
\frac{\mu(r)^2}{r}\,dt+O(L^2).
\label{eq:diag-sum}
\end{align}

Since $\mu(r)^2=\sum_{d^2 | r}\mu (d)$, the inner sum over $r$ becomes
\[
\begin{aligned}
\sum_{\substack{r\le t\\r\ \mathrm{odd}}}
\frac{\mu(r)^2}{r}
&=
\sum_{\substack{d\le\sqrt{t}\\d\ \mathrm{odd}}}
\frac{\mu(d)}{d^2}
\sum_{\substack{k\le t/d^2\\k\ \mathrm{odd}}}
\frac1k \\
&=
\sum_{\substack{d\le\sqrt t\\d\text{ odd}}}
\frac{\mu(d)}{d^2}
\left(\frac12\log\frac{t}{d^2}+O(1)\right)\\
&=
\frac12\log t
\sum_{\substack{d\le\sqrt t\\d\text{ odd}}}\frac{\mu(d)}{d^2}
-
\sum_{\substack{d\le\sqrt t\\d\text{ odd}}}
\frac{\mu(d)\log d}{d^2}
+O(1)\\
&=\frac{2}{3\zeta(2)}\log t+O(1).
\end{aligned}
\]

Taking $x=\log t$, \eqref{eq:diag-sum} gives
\begin{align}
 D_p=&\frac1{6\zeta(2)(1-2^{-1/2})^2}
 \int_0^{\log U}\left((\log U-x)+(\log V-x)\right)x \,dx \notag\\
 &+O\left(\int_0^{\log U}\left((\log U-x)+(\log V-x)\right) \,dx\right)\notag\\
 =&\frac c2\alpha^2(3\beta-\alpha)L^3
 +O(L^2).\label{eq:diag-polynomial}
\end{align}

The prime number theorem in arithmetic progressions
and partial summation imply
\begin{align*}
 \sum_{p\equiv1\ (8)}(\log p)\Phi\left(\frac pX\right)
 &=\frac X4\int\Phi(x)\,dx+O\left(\frac X L \right)\\
 &=\frac X8+O\left(\frac X L \right).
\end{align*}
Then we have 
\begin{equation}\label{eq:diag}
 M^{\square}=\frac c8XL^3
 \frac{\alpha^2(3\beta-\alpha)}2+O(XL^2).
\end{equation}
Equations
\eqref{eq:offdiag} and \eqref{eq:diag} complete the proof of Proposition \ref{prop:moments}.

\section{An asymptotic formula for the second moment}
\begin{proof}[Proof of Theorem~\ref{thm:main}]
Recall that
\[
 S(X)=\sum_{p\equiv1\pmod8}(\log p)\Phi\left(\frac pX\right)L(1/2,\chi_p)^2,\quad
 T_\delta=M_{1-\delta,1-\delta},\quad
 M_\delta=M_{1-\delta,1},
\]
\[
 R_\delta=\sum_{p\equiv1\pmod8}(\log p)\Phi\left(\frac pX\right)|A_1(p)-A_{1-\delta}(p)|^2,
\]
and the identity \eqref{eq:mixed-identity}
$$
 S(X)=2M_\delta-T_\delta+R_\delta.
$$
Proposition \ref{prop:moments} yields
\begin{align*}
 2M_\delta-T_\delta
 =\frac c8XL^3(1-3\delta^2+2\delta^3)+O(XL^2).
\end{align*}
By the weighted extension of Proposition~\ref{prop:tail}
given at the end of Section~\ref{sec:tail}, we have
$0\le R_\delta\ll\delta XL^3$.
Therefore $\delta=4\kappa/h$ and \eqref{eq:mixed-identity} imply
\begin{equation}\label{eq:smoothed}
 S(X)=\frac c8X(\log X)^3+
 O\!\left(\frac{X(\log X)^3}{\log_4X}\right).
\end{equation}
Removing the smoothing and summing over dyadic intervals, as
described in Section~1.2, gives \eqref{eq:main} with the same
relative error and completes the proof.
\end{proof}

\noindent\textbf{Acknowledgements.}
The author is grateful to Prof. Yongxiao Lin and Dr. Quanli Shen for suggesting this problem in 2025.
The author is especially grateful to his advisor Prof.~Yongxiao Lin for his guidance
and support throughout this work.
The author would also like to thank Prof.~Xiannan Li, Prof.~Zhining Wei and
Prof.~Xiaosheng Wu for their encouragement and helpful suggestions.

\bigskip
\noindent
Institute of Data Science, Shandong University, Jinan, Shandong 250100, China

\noindent
Email: \href{mailto:jiachengli@mail.sdu.edu.cn}
{\texttt{jiachengli@mail.sdu.edu.cn}}


\begin{thebibliography}{99}
\bibitem{BP}
S.~Baluyot and K.~Pratt,
\emph{Dirichlet $L$-functions of quadratic characters of prime conductor
at the central point},
J. Eur. Math. Soc. \textbf{24} (2022), 369--460.
\href{https://doi.org/10.4171/JEMS/1084}{doi:10.4171/JEMS/1084}.



\bibitem{CFKRS}
J.~B.~Conrey, D.~W.~Farmer, J.~P.~Keating, M.~O.~Rubinstein,
and N.~C.~Snaith,
\emph{Integral moments of $L$-functions},
Proc. London Math. Soc. (3) \textbf{91} (2005), 33--104.
\href{https://doi.org/10.1112/S0024611504015175}{doi:10.1112/S0024611504015175}.

\bibitem{CI-cubic}
J.~B.~Conrey and H.~Iwaniec,
\emph{The cubic moment of central values of automorphic
$L$-functions},
Ann. of Math. (2) \textbf{151} (2000), 1175--1216.
\href{https://doi.org/10.2307/121132}{doi:10.2307/121132}.





\bibitem{Davenport}
H.~Davenport,
\emph{Multiplicative Number Theory},
3rd ed., revised and with a preface by H.~L.~Montgomery,
Graduate Texts in Mathematics, vol.~74,
Springer-Verlag, New York, 2000.



\bibitem{HB-sieve}
D.~R.~Heath-Brown,
\emph{A mean value estimate for real character sums},
Acta Arith. \textbf{72} (1995), 235--275.
\href{https://doi.org/10.4064/aa-72-3-235-275}{doi:10.4064/aa-72-3-235-275}.

\bibitem{Ingham-density}
A.~E.~Ingham,
\emph{On the estimation of $N(\sigma,T)$},
Quart. J. Math. Oxford Ser. \textbf{11} (1940), 201--202.
\href{https://doi.org/10.1093/qmath/os-11.1.201}
{doi:10.1093/qmath/os-11.1.201}.

\bibitem{Iwaniec-sieve}
H.~Iwaniec,
\emph{Sieve Methods},
graduate course lecture notes,
Rutgers University, Spring 1996.

\bibitem{IK}
H.~Iwaniec and E.~Kowalski,
\emph{Analytic Number Theory},
American Mathematical Society Colloquium Publications,
vol.~53, American Mathematical Society,
Providence, RI, 2004.
\href{https://doi.org/10.1090/coll/053}
{doi:10.1090/coll/053}.






\bibitem{Jutila}
M.~Jutila,
\emph{Zero-density estimates for $L$-functions},
Acta Arith. \textbf{32} (1977), 55--62.


\bibitem{Jutila-moments}
M.~Jutila,
\emph{On the mean value of $L(1/2,\chi)$ for real characters},
Analysis \textbf{1} (1981), 149--161.

\bibitem{KatzSarnak}
N.~M.~Katz and P.~Sarnak,
\emph{Zeroes of zeta functions and symmetry},
Bull. Amer. Math. Soc. (N.S.)
\textbf{36} (1999), 1--26.
\href{https://doi.org/10.1090/S0273-0979-99-00766-1}
{doi:10.1090/S0273-0979-99-00766-1}.

\bibitem{KeatingSnaith}
J.~P.~Keating and N.~C.~Snaith,
\emph{Random matrix theory and $L$-functions at $s=1/2$},
Comm. Math. Phys. \textbf{214} (2000), 91--110.

\bibitem{Li-twists}
X.~Li,
\emph{Moments of quadratic twists of modular $L$-functions},
Invent. Math. \textbf{237} (2024), 697--733.

\bibitem{Liu}
Z.~Liu,
\emph{Explicit quadratic large sieve inequality},
Acta Arith. \textbf{223} (2026), no.~3, 227--252.


\bibitem{Montgomery-topics}
H.~L.~Montgomery,
\emph{Topics in Multiplicative Number Theory},
Lecture Notes in Mathematics, vol.~227,
Springer-Verlag, Berlin--New York, 1971.
\href{https://doi.org/10.1007/BFb0060851}
{doi:10.1007/BFb0060851}.


\bibitem{MV}
H.~L.~Montgomery and R.~C.~Vaughan,
\emph{Multiplicative Number Theory I: Classical Theory},
Cambridge Studies in Advanced Mathematics, vol.~97,
Cambridge University Press, Cambridge, 2007.

\bibitem{Rudin}
W.~Rudin,
\emph{Real and Complex Analysis},
3rd ed., McGraw-Hill, New York, 1987.

\bibitem{Shen-fourth}
Q.~Shen,
\emph{The fourth moment of quadratic Dirichlet $L$-functions},
Math. Z. \textbf{298} (2021), 713--745.
\url{https://arxiv.org/abs/1907.01107}.

\bibitem{ShenStucky}
Q.~Shen and J.~Stucky,
\emph{The fourth moment of quadratic Dirichlet $L$-functions II},
Algebra Number Theory (to appear).
\url{https://arxiv.org/abs/2402.01497}.

\bibitem{Sound-quadratic}
K.~Soundararajan,
\emph{Nonvanishing of quadratic Dirichlet $L$-functions at $s=1/2$},
Ann. of Math. (2) \textbf{152} (2000), 447--488.
\url{https://arxiv.org/abs/math/9902163}.



\bibitem{SoundYoung}
K.~Soundararajan and M.~P.~Young,
\emph{The second moment of quadratic twists of modular $L$-functions},
J. Eur. Math. Soc. \textbf{12} (2010), no.~5, 1097--1116.

\bibitem{Young-first}
M.~P.~Young,
\emph{The first moment of quadratic Dirichlet $L$-functions},
Acta Arith. \textbf{138} (2009), 73--99.
\href{https://doi.org/10.4064/aa138-1-4}{doi:10.4064/aa138-1-4}.



\bibitem{Young-third}
M.~P.~Young,
\emph{The third moment of quadratic Dirichlet $L$-functions},
Selecta Math. (N.S.) \textbf{19} (2013), 509--543.
\href{https://doi.org/10.1007/s00029-012-0104-4}{doi:10.1007/s00029-012-0104-4}.







\end{thebibliography}
\end{document}